\documentclass[11pt]{article}
\usepackage[margin=1in]{geometry}
\usepackage{amsmath,amssymb,amsthm,mathtools}
\usepackage[T1]{fontenc}
\usepackage{lmodern,microtype,xcolor,enumitem,tikz}
\usepackage[hidelinks]{hyperref}
\numberwithin{equation}{section}

\newtheorem{theorem}{Theorem}[section]
\newtheorem{lemma}[theorem]{Lemma}

\newtheorem{corollary}[theorem]{Corollary}
\newtheorem{remark}[theorem]{Remark}

\newtheorem{question}[theorem]{Question}

\newcommand{\N}{N}

\title{Degree Bounds for Positively Curved Graphs\\with Forbidden Even Cycles}

\author{Linyuan Lu\thanks{University of South Carolina, Columbia, SC 29208,
\texttt{lu@math.sc.edu}.
The author was supported in part by NSF grants DMS 2038080 and DMS 2601952.
}}
\date{\today}

\begin{document}
\maketitle

\begin{abstract}
Let \(k\ge3\) be an integer. We prove that every locally finite connected
graph \(G\) with positive Lin--Lu--Yau curvature, minimum degree at
least \(k\), and no cycle of length \(2k\) satisfies
\(\Delta(G)\le161k^2\). For \(k=3\), we obtain the sharp bound
\(\Delta(G)\le8\). We also construct connected \(Q_3\)-free graphs
with positive curvature and arbitrarily large minimum degree.
\end{abstract}

\section{Introduction}
A connected graph is \emph{positively curved} if its Lin--Lu--Yau Ricci
curvature is positive on every edge. If its degrees are bounded, then
its positive edge curvatures are bounded away from zero. The discrete
Bonnet--Myers theorem therefore bounds its diameter, and hence its
order, in terms of its maximum degree~\cite{LLY,SongDraft}. This
motivates the search for structural conditions that bound the maximum
degree.

Lu and Wang~\cite{LuWangPlanar} proved that every positively curved
planar graph of minimum degree at least three has maximum degree at
most \(17\). The sharp upper bound on the order of such graphs remains
open. For positively curved outerplanar graphs of minimum degree at
least two, Brooks et al.~\cite{BrooksOuter} proved the sharp bound
\(\Delta(G)\le9\), and Liu, Lu, and Wang~\cite{LiuLuWangOuter} proved
the sharp bound \(|V(G)|\le10\).

Bai, Liu, and Song~\cite{BaiLiuSong} obtained sharp degree bounds
and bounds on the order of positively curved graphs of minimum degree
at least two with no \(K_{2,t}\) minor. For \(t\ge5\), Song~\cite{SongDraft}
proved that every positively curved \(K_t\)-minor-free graph \(G\) with
\(\delta(G)\ge t-1\) satisfies
\[
 \Delta(G)=O\bigl(t^5(\log t)^{3/2}\bigr),\qquad
 |V(G)|=O\bigl(t^{31}(\log t)^9\bigr).
\]
In~\cite{Topo}, we improved these bounds to
\(\Delta(G)=O(t^3(\log t)^{3/2})\) and
\(|V(G)|=O(t^{19}(\log t)^9)\). Under the same minimum degree
and curvature assumptions, we also proved that
\(\Delta(G)=O(t^7)\) if \(G\) contains no subdivision of \(K_t\).

Write \(K_t^{(2)}\) for the graph obtained by subdividing every edge of
\(K_t\) exactly once. For \(t\ge5\), we proved in~\cite{Topo} that
every positively curved \(K_t^{(2)}\)-free graph \(G\) with
\(\delta(G)\ge t\) satisfies
\[
 \Delta(G)\le \exp(Ct\log t)
\]
for an absolute constant \(C\). A Hamilton cycle of \(K_t\) becomes
a \(C_{2t}\) in \(K_t^{(2)}\). Thus the exponential bound applies in
particular to \(C_{2t}\)-free graphs. Our main result gives a quadratic
bound for this class.

\begin{theorem}\label{thm:main}
Let \(k\ge3\) be an integer. If \(G\) is a \(C_{2k}\)-free positively
curved graph with \(\delta(G)\ge k\), then
\[
 \Delta(G)\le161k^2.
\]
\end{theorem}

\begin{remark}
Corollary~\ref{cor:poly} gives the uniform constant \(161\). Optimizing
the parameters asymptotically yields a leading coefficient of
approximately \(160.968\).

The minimum degree assumption is sharp. For \(n\ge k+1\), let
\(G=K_{k-1}\vee E_{n-k+1}\), where \(E_m\) is the edgeless graph on
\(m\) vertices and \(\vee\) denotes the join. This graph is positively
curved by~\cite[Proposition~1.2]{SongDraft}, with
\(\delta(G)=k-1\) and \(\Delta(G)=n-1\). Every cycle uses at most
as many vertices of the independent set as of the clique, so its length
is at most \(2k-2\).
\end{remark}

For \(k=3\), we determine the optimal bound.
\begin{theorem}\label{thm:c6}
If \(G\) is a \(C_6\)-free positively curved graph with
\(\delta(G)\ge3\), then
\[
 \Delta(G)\le8.
\]
\end{theorem}

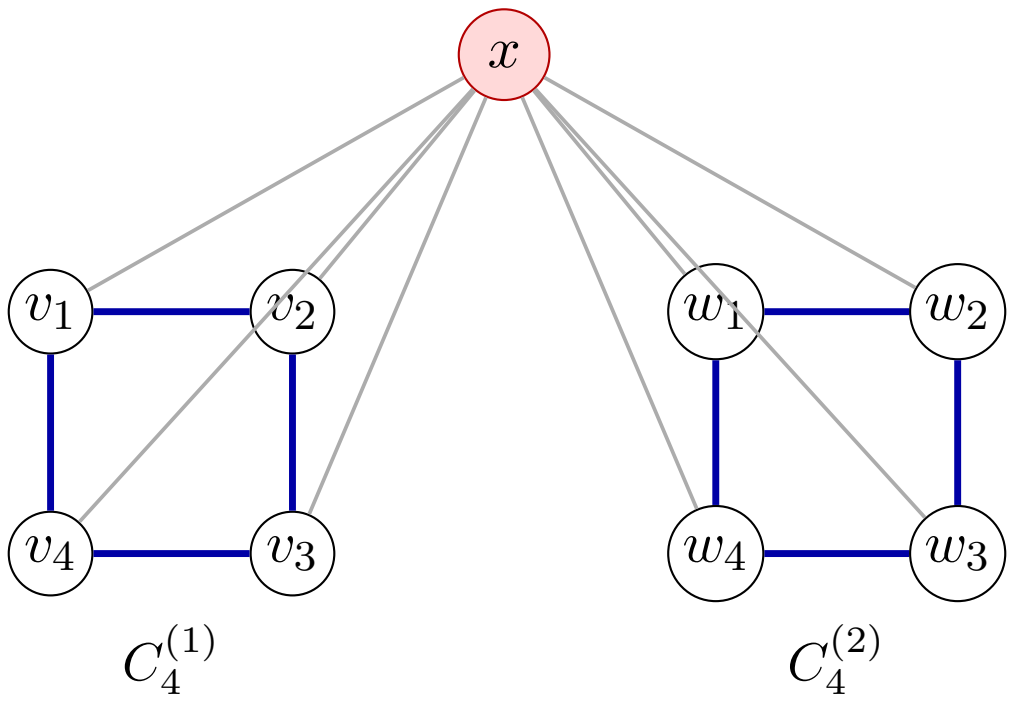
\begin{figure}[htbp]
\centering
\begin{tikzpicture}[
  vertex/.style={circle,draw=black,fill=white,inner sep=1.4pt,minimum size=5.5mm},
  hub/.style={circle,draw=red!70!black,fill=red!15,inner sep=1.8pt,minimum size=6mm},
  spoke/.style={draw=gray!65,line width=0.7pt},
  rim/.style={draw=blue!65!black,line width=1.3pt}
]
  \node[hub] (x) at (0,2.5) {$x$};
  \node[vertex] (v1) at (-3,0.8) {$v_1$};
  \node[vertex] (v2) at (-1.4,0.8) {$v_2$};
  \node[vertex] (v3) at (-1.4,-0.8) {$v_3$};
  \node[vertex] (v4) at (-3,-0.8) {$v_4$};
  \node[vertex] (w1) at (1.4,0.8) {$w_1$};
  \node[vertex] (w2) at (3,0.8) {$w_2$};
  \node[vertex] (w3) at (3,-0.8) {$w_3$};
  \node[vertex] (w4) at (1.4,-0.8) {$w_4$};
  \foreach \v in {v1,v2,v3,v4,w1,w2,w3,w4}
    \draw[spoke] (x)--(\v);
  \draw[rim] (v1)--(v2)--(v3)--(v4)--(v1);
  \draw[rim] (w1)--(w2)--(w3)--(w4)--(w1);
  \node[font=\small] at (-2.2,-1.5) {$C_4^{(1)}$};
  \node[font=\small] at (2.2,-1.5) {$C_4^{(2)}$};
\end{tikzpicture}
\caption{The extremal graph \(K_1\vee(C_4\cup C_4)\). Each gray spoke has
curvature \(5/24\), and each blue cycle edge has curvature \(1\).}
\label{fig:extremal-c6}
\end{figure}

The graph \(K_1\vee(C_4\cup C_4)\) in Figure~\ref{fig:extremal-c6}
attains equality.

For comparison, Lin and You~\cite{LinYou} classified the positively
curved \(C_4\)-free graphs of minimum degree at least two. Their list is
\[
 C_3,\quad C_5,\quad F_2,\quad F_3,\quad T,\quad L(\text{Petersen}).
\]
Here \(F_j\) is the friendship graph obtained by identifying one vertex
from each of \(j\) disjoint triangles. The graph \(T\) is obtained from
a disjoint triangle and claw \(K_{1,3}\) by adding a perfect matching
between the vertices of the triangle and the leaves of the claw. The
last graph is the line graph of the Petersen graph. The sharp maximum
degree bound in this case is \(6\), attained by \(F_3\).

Section~\ref{sec:prelim} recalls the curvature and extremal graph
inequalities used in the proofs. In Section~\ref{sec:uwz} we partition
the neighborhood of an arbitrary vertex \(x\) and bound the sizes
of the exceptional sets. In Section~\ref{sec:shadow} we construct a
colored shadow graph. Section~\ref{sec:quadratic} uses upper and lower
bounds on its number of edges to bound \(d(x)\) and prove
Theorem~\ref{thm:main}. Section~\ref{sec:c6} proves
Theorem~\ref{thm:c6}. Section~\ref{sec:questions} asks which forbidden
subgraphs force a degree bound and gives a family of counterexamples
to a possible characterization.

\section{Preliminaries}\label{sec:prelim}
All graphs are simple and locally finite. We write \(d(v)=|N(v)|\),
\(N[v]=N(v)\cup\{v\}\), and \(N(S)=\bigcup_{v\in S}N(v)\).
In particular, \(N(S)\) may meet \(S\). We use
\(\Delta(G)=\sup_{v\in V(G)}d(v)\), allowing the value \(+\infty\).
A graph is \(H\)-free if it contains no subgraph isomorphic to \(H\).
We write \(P_\ell\) for the path on \(\ell\) vertices and \(C_\ell\)
for the cycle of length \(\ell\).

For \(0\le\alpha<1\) and a vertex
$x$ with $d(x)>0$, let $m_x^\alpha$ be the probability measure that places mass
$\alpha$ at $x$ and distributes the remaining mass uniformly over $N(x)$:
\[
 m_x^\alpha(x)=\alpha,\qquad
 m_x^\alpha(z)=\frac{1-\alpha}{d(x)}\ (z\in N(x)),
\]
with zero mass elsewhere. For finitely supported probability measures $\mu,\nu$ on $V(G)$,
their 1-Wasserstein distance is
\[
 W_1(\mu,\nu)=\min_{\pi\in\Pi(\mu,\nu)}
       \sum_{u,v\in V(G)} d(u,v)\pi(u,v),
\]
where $\Pi(\mu,\nu)$ is the set of couplings of $\mu$ and $\nu$.
For distinct vertices $x,y$ in the same component, define the Ollivier curvature
\[
 \kappa_\alpha(x,y)=1-\frac{W_1(m_x^\alpha,m_y^\alpha)}{d(x,y)}.
\]
The Lin--Lu--Yau curvature is defined by the limit
\[
 \kappa(x,y)=\lim_{\alpha\uparrow1}
       \frac{\kappa_\alpha(x,y)}{1-\alpha},
\]
which exists for locally finite graphs \cite{LLY}. For an edge $xy$,
Kantorovich duality \cite{MW} gives the formula
\begin{equation}\label{eq:dual-test}
\begin{aligned}
 \kappa(x,y)=\inf_f\bigl(\Delta f(x)-\Delta f(y)\bigr),
 \qquad
 \Delta f(v)=\frac1{d(v)}\sum_{u\in N(v)}(f(u)-f(v)),
\end{aligned}
\end{equation}
where the infimum is over all functions $f:V(G)\to\mathbb R$ satisfying
$|f(u)-f(v)|\le1$ for every edge $uv$ and $f(y)-f(x)=1$. More generally,
for a geodesic
$x=v_0,v_1,\ldots,v_\ell=y$, the Wasserstein triangle inequality implies
\[
 \kappa(x,y)\ge\frac1\ell\sum_{i=1}^{\ell}
                    \kappa(v_{i-1},v_i).
\]
In particular, positive curvature on every edge implies positive curvature
between every pair of distinct vertices in the same component.
For \(A\subseteq V(G)\), write \(d_A(v)=|N(v)\cap A|\).

We use the following form of the Lu--Wang inequality
\cite[Lemma~3]{LuWangPlanar}. We include the argument because it
requires neither planarity nor an ordering of the endpoint degrees.
\begin{lemma}[Lu--Wang test-set inequality]\label{lem:LW}
Let $xy\in E(G)$, put $D=d(x)$, $d=d(y)$,
$C_{xy}=N(x)\cap N(y)$, and $c=|C_{xy}|$. For every nonempty
$S\subseteq N(y)\setminus\{x\}$, let $s=|S|$ and
$\sigma=|S\cap N(x)|$. If $\kappa(x,y)>0$, then
\begin{equation}\label{eq:LW}
 \bigl|N(S)\cap(N(x)\setminus N(y))\bigr|
>\frac{Ds}{d}-(\sigma+c+1).
\end{equation}
\end{lemma}

\begin{proof}
Put \(B=N(S)\cap(N(x)\setminus N(y))\). Define \(f\) to be \(1\)
on \(S\cup\{y\}\), \(-1\) on \(N(x)\setminus(N(S)\cup N(y))\),
and \(0\) elsewhere. Since \(S\ne\varnothing\), we have \(y\in B\).
No edge joins the two nonzero level sets, so \(f\) is \(1\)-Lipschitz.
Also \(f(x)=0\) and \(f(y)=1\). By \eqref{eq:dual-test},
\[
 0<\kappa(x,y)\le
 \frac{1+\sigma-(D-c-|B|)}{D}-\frac{s-d}{d}
 =\frac{1+\sigma+c+|B|}{D}-\frac{s}{d}.
\]
Rearranging gives \eqref{eq:LW}.
\end{proof}

We next recall the path bound of Erd\H{o}s and Gallai~\cite{EG}.
\begin{theorem}[Erd\H{o}s--Gallai]\label{thm:EG}
For integers \(m\ge1\) and \(\ell\ge2\), the maximum number of edges
in a \(P_\ell\)-free graph on \(m\) vertices satisfies
\begin{equation}\label{eq:EG}
 \operatorname{ex}(m,P_\ell)\le\frac{\ell-2}{2}m.
\end{equation}
\end{theorem}

\begin{lemma}\label{lem:endpoint}
Let \(s\ge1\) be an integer and let \(B\) be a finite bipartite graph with parts \(X,Y\). If \(B\) has no \(P_{2s+1}\)
whose endpoints both lie in \(Y\), then
\begin{equation}\label{eq:endpoint}
e(B)\le s|X|+(s-1)|Y|.
\end{equation}
\end{lemma}

\begin{proof}
Induct on \(|X|+|Y|\). If a vertex \(x\in X\) has degree at most \(s\),
or a vertex \(y\in Y\) has degree at most \(s-1\), delete it and apply
induction. Otherwise, every \(x\in X\) has degree at least \(s+1\) and
every \(y\in Y\) has degree at least \(s\). Starting from any
\(y_0\in Y\), greedily construct
\[
y_0,x_1,y_1,x_2,y_2,\ldots,x_s,y_s.
\]
At stage \(i\), the current vertex in \(Y\) has at least \(s\)
neighbors in \(X\), of which at most \(i-1\le s-1\) have already
been used. Then \(x_i\) has at least \(s+1\) neighbors in \(Y\), of
which at most \(i\le s\) have been used. Thus every choice can be
made with distinct vertices, producing the forbidden \(P_{2s+1}\), a
contradiction.
\end{proof}

\begin{lemma}
\label{lem:mono-degree}
Let \(k\ge2\) and let \(F\) be an edge-colored graph on \(n\) vertices
with no rainbow \(P_k\), that is, no path on \(k\) vertices whose edges
have distinct colors. Suppose that at each vertex at most \(\mu\)
incident edges have any given color. Then
\[
e(F)\le (k-2)(\mu+1)n.
\]
\end{lemma}

\begin{proof}
Every nonempty subgraph \(F'\subseteq F\) also has no rainbow \(P_k\). Let
\(P\) be a longest rainbow path in \(F'\), of length \(\ell\le k-2\),
and let \(v\) be an endpoint. Any edge from \(v\) to a vertex outside
\(P\) must have one of the \(\ell\) colors already used on \(P\), or
else it extends \(P\) to a longer rainbow path. Each such color occurs
on at most \(\mu\) edges incident with \(v\), while at most \(\ell\)
neighbors of \(v\) lie on \(P\). Thus \(d_{F'}(v)\le\ell(\mu+1)\le
(k-2)(\mu+1)\). Every nonempty subgraph has a vertex of degree at most this
bound, so \(F\) is \((k-2)(\mu+1)\)-degenerate and has at most
\((k-2)(\mu+1)n\) edges.
\end{proof}

\begin{remark}
For proper edge colorings, Ergemlidze, Gy\H{o}ri, and
Methuku~\cite{EGM} proved an upper bound of order \(kn\) for the
rainbow Tur\'an number of \(P_k\). Lemma~\ref{lem:mono-degree}
allows arbitrary edge colorings at the cost of a factor depending on
the maximum monochromatic degree.
\end{remark}

\section{The \texorpdfstring{\(U,W,Z\)}{U, W, Z} decomposition}\label{sec:uwz}
Throughout Sections~\ref{sec:uwz}--\ref{sec:quadratic}, let \(k\ge3\)
and let \(G\) be a \(C_{2k}\)-free positively curved graph with
\(\delta(G)\ge k\). Fix an arbitrary vertex \(x\), put \(D=d(x)\),
and let \(A=N(x)\). All sets used in the following neighborhood
decomposition of Song~\cite{SongDraft} lie within distance two of
\(x\) and are therefore finite.
Choose \(\eta>k-1\) and write \(r=\lceil\eta\rceil\). Define
\[
U=\{v\ne x:|N(v)\cap A|\ge\eta\},\qquad
U_1=U\cap A,\qquad U_2=U\setminus A,
\]
\[
W=\{a\in A:|N(a)\cap U|\ge k-1\},\qquad
Z=A\setminus(U\cup W).
\]
Let \(q\) denote the number of vertices of \(A\) outside \(Z\). Thus
\[
q=|A\setminus Z|=|U_1|+|W\setminus U|.
\]
For each \(y\in Z\), define
\[
R_y=N(y)\setminus(U\cup\{x\}),\qquad
C_y=\{v\in A\setminus\{y\}:N(v)\cap R_y\ne\varnothing\}.
\]

In \cite{SongDraft,Topo}, the threshold $\eta$ is chosen proportional to
$D$, with a coefficient depending on the clique parameter. Here we choose
$\eta=O_k(1)$, independent of $D$.

\begin{figure}[htbp]
\centering
\begin{tikzpicture}[line cap=round,line join=round,every node/.style={font=\small}]
  \fill[blue!4] (0,0) ellipse (4.15 and 1.56);
  \filldraw[fill=green!10,draw=green!45!black,line width=.8pt]
    (-2.06,.24) ellipse (1.41 and .74);
  \filldraw[fill=violet!9,draw=violet!65!black,line width=.8pt]
    (2.06,.24) ellipse (1.41 and .74);
  \filldraw[fill=orange!15,draw=orange!75!black,line width=.8pt]
    (0,-1.24) ellipse (1.68 and .82);
  \draw[blue!65!black,line width=.9pt] (0,0) ellipse (4.15 and 1.56);

  \coordinate (root) at (0,2.42);
  \coordinate (first) at (1.28,-.08);
  \coordinate (second) at (2.74,.08);
  \coordinate (witness) at (4.80,-1.03);
  \foreach \p in {(-2.90,.08),(-2.13,-.09),(-1.25,.17)}
    \draw[gray!60,line width=.45pt] (root)--\p
      node[circle,fill=green!45!black,inner sep=1.65pt] {};
  \foreach \p in {(-.49,-1.23),(.18,-.76),(.87,-1.17)}
    \draw[gray!60,line width=.45pt] (root)--\p
      node[circle,fill=orange!75!black,inner sep=1.65pt] {};
  \fill[orange!75!black] (.35,-1.81) circle (1.65pt);
  \draw[gray!60,line width=.45pt] (first)--(root)--(second);
  \draw[violet!80!black,dashed,line width=.9pt]
    (first)--(witness)--(second);
  \fill[violet!70!black] (first) circle (1.65pt)
    node[above right,inner sep=2pt,text=black] {$y$};
  \fill[violet!70!black] (second) circle (1.65pt)
    node[above right,inner sep=2pt,text=black] {$y'$};
  \fill (witness) circle (1.65pt)
    node[right,inner sep=3pt] {$z\in R_y$};
  \fill (root) circle (1.8pt) node[above,inner sep=2pt] {$x$};
  \node[blue!65!black] at (-3.38,1.43) {$A=N(x)$};
  \node[green!40!black,fill=green!10,inner sep=1.3pt]
    at (-2.15,.61) {$W\setminus U$};
  \node[violet!70!black,fill=violet!9,inner sep=1.3pt]
    at (1.86,.64) {$Z$};
  \node[orange!60!black] at (-1.10,-1.09) {$U$};
\end{tikzpicture}
\caption{The neighborhood decomposition, following Figure~1
of~\cite{SongDraft}. The sets \(U\cap A\), \(W\setminus U\), and \(Z\)
partition \(A=N(x)\). The dashed edges show that \(y\) and \(y'\)
have a common neighbor \(z\in R_y\), so \(y'\in C_y\).
Other edges are omitted.}
\label{fig:neighborhood-sets}
\end{figure}
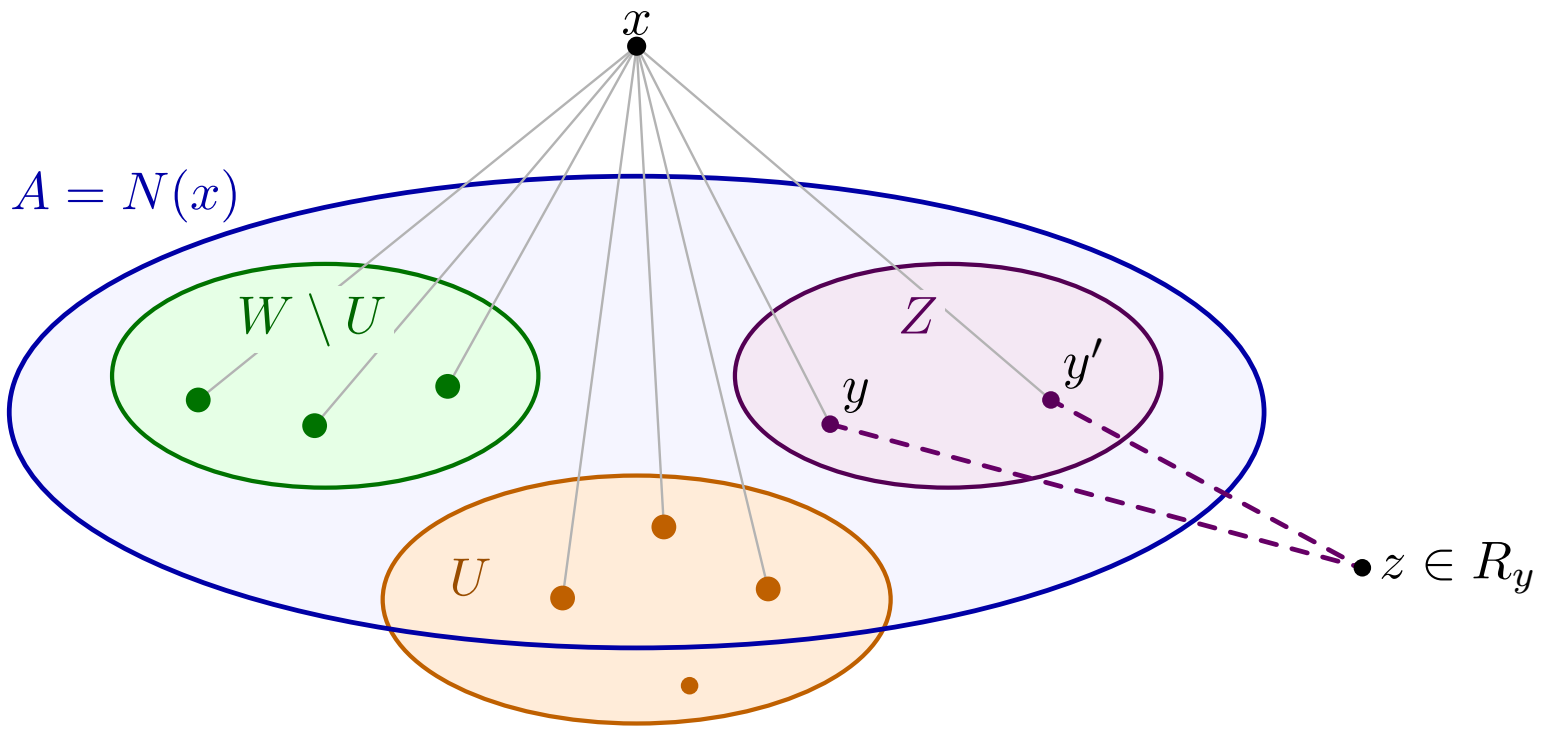

Figure~\ref{fig:neighborhood-sets} illustrates the partition and the
common-neighbor witnesses used to define the shadow graph.

\begin{lemma}\label{lem:W} We have
\begin{equation}\label{eq:W}
|W\setminus U|\le |U|,
\qquad |W|\le 2|U|.
\end{equation}
\end{lemma}

\begin{proof}
Put \(W_0=W\setminus U\) and let \(B\) consist of the edges of \(G\)
between \(U\) and \(W_0\). Each \(w\in W_0\) has at least
\(k-1\) neighbors in \(U\). There is no \(P_{2k-1}\) with both
endpoints in \(W_0\), since closing such a path through \(x\) gives
a \(C_{2k}\).

Suppose \(|W_0|>|U|\), and choose a maximum matching \(M\) in
\(B\). Some \(w_0\in W_0\) is unmatched. Every neighbor of
\(w_0\) is matched, or else \(M\) could be enlarged. Direct each
nonmatching edge \(wu\), when \(u\) is matched to \(w'\), as an
arc \(w\to w'\). For any vertex \(w\) reached from \(w_0\),
all its neighbors in \(U\) are matched. Indeed, an edge to an unmatched
vertex of \(U\) would extend the alternating path from \(w_0\) to
\(w\) to an augmenting path for \(M\). Thus \(w_0\) has at least
\(k-1\) outgoing arcs, and each reached matched vertex has at least
\(k-2\) outgoing arcs, excluding its matching edge.

Take a longest directed path starting at \(w_0\), say
\(w_0,w_1,\ldots,w_h\). Its endpoint has at least \(k-2\)
distinct outneighbors. None is \(w_0\) or the endpoint itself, and
all must already lie on the path, so \(h-1\ge k-2\). Hence
\(h\ge k-1\). The first \(k-1\) arcs, together with their matching
edges, form a \(P_{2k-1}\) whose endpoints lie in \(W_0\), a
contradiction. Therefore \(|W_0|\le |U|\). Since
\(W\cap U\subseteq U\), the bound on \(W\) follows.
\end{proof}

\begin{lemma}\label{lem:U-bounds}
Assume \(\eta>k-1\). Then
\begin{equation}\label{eq:U-bounds}
|U_1|\le\frac{(2k-3)D}{\eta},
\qquad
|U_2|\le\frac{(k-2)D}{\eta-k+1}.
\end{equation}
\end{lemma}

\begin{proof}
The graph \(G[A]\) is \(P_{2k-1}\)-free. A path on \(2k-1\) vertices
in \(A\), together with \(x\), would form a \(C_{2k}\). Every vertex
of \(U_1\) has at least \(\eta\) neighbors in \(A\). Hence
Theorem~\ref{thm:EG} gives
\[
\eta|U_1|\le \sum_{u\in U_1}d_{G[A]}(u)
\le 2e(G[A])\le (2k-3)D,
\]
proving the first estimate.

For the second, take the bipartite incidence graph \(B\) with parts
\(U_2\) and \(A\), joining \(u\in U_2\) to its neighbors in \(A\).
It has no \(P_{2k-1}\) with both endpoints in \(A\), since such a path
and \(x\) would form a \(C_{2k}\) in \(G\). Apply
Lemma~\ref{lem:endpoint} with \(s=k-1\), \(X=U_2\), and \(Y=A\) to obtain
\[
e(B)\le(k-1)|U_2|+(k-2)D.
\]
On the other hand, each vertex in \(U_2\) has at least \(\eta\)
neighbors in \(A\), so \(e(B)\ge\eta|U_2|\). Thus
\((\eta-k+1)|U_2|\le(k-2)D\), proving the second estimate.
\end{proof}
Combining \eqref{eq:W} and \eqref{eq:U-bounds} gives
\begin{equation}\label{eq:q-bound}
q=|U_1|+|W\setminus U|
\le 2|U_1|+|U_2|
\le \alpha D,
\quad
\alpha=\frac{2(2k-3)}{\eta}
+\frac{k-2}{\eta-k+1}.
\end{equation}

\section{The colored shadow graph on \texorpdfstring{\(Z\)}{Z}}\label{sec:shadow}

Assume \(\alpha<1\). By \eqref{eq:q-bound},
\(|Z|=D-q\ge(1-\alpha)D>0\).
For \(y\in Z\), put \(s_y=|R_y|\). Since \(y\notin W\) and
\(d(y)\ge k\), we have
\[
 s_y=d(y)-1-|N(y)\cap U|\ge d(y)-k+1\ge1.
\]
Define a simple graph \(R\) on \(Z\) by joining two distinct vertices
if they have a common neighbor outside \(U\cup\{x\}\). Thus
\(N_R(y)=C_y\cap Z\). For each edge, choose one such common neighbor
as its color.

Set
\[
M=2(k-2)(r-1)+(r-2)\left(3k-5+(k-1)\frac{\alpha}{1-\alpha}\right).
\]

\begin{lemma}\label{lem:R-upper} We have
\begin{equation}\label{eq:R-upper}
|E(R)|\le \frac{M}{2}|Z|.
\end{equation}
\end{lemma}

\begin{proof}
Let \(R_{\rm out}\) consist of the edges whose chosen color lies outside
\(Z\). A rainbow \(P_k\) in \(R_{\rm out}\) lifts to an alternating
path through distinct witnesses, all outside \(Z\), with endpoints in
\(Z\subseteq A\). Closing through \(x\) gives a \(C_{2k}\), so
\(R_{\rm out}\) has no rainbow \(P_k\). Each color has monochromatic
degree at most \(r-2\), since its witness has at most \(r-1\) neighbors
in \(A\). Lemma~\ref{lem:mono-degree} gives
\[
|E(R_{\rm out})|\le(k-2)(r-1)|Z|.
\]

It remains to count edges whose chosen color lies in \(Z\). For \(t\in Z\),
all such edges colored \(t\) correspond to pairs in \(N(t)\cap Z\), so
their number is at most \(\binom{d_{G[A]}(t)}2\). Since \(t\notin U\),
\(d_{G[A]}(t)\le r-1\), and therefore
\[
|E(R\setminus R_{\rm out})|
\le\sum_{t\in Z}\binom{d_{G[A]}(t)}2
\le\frac{r-2}{2}\sum_{t\in Z}d_{G[A]}(t).
\]
Put \(Q=A\setminus Z\), so \(|Q|=q\). The graph \(G[A]\) is
\(P_{2k-1}\)-free, and so is \(G[Z]\). Moreover, the bipartite graph
between \(Q\) and \(Z\) has no \(P_{2k-1}\) with both endpoints in
\(Z\), since such a path together with \(x\) would form a \(C_{2k}\).
The Erd\H{o}s--Gallai bound and Lemma~\ref{lem:endpoint} imply
\[
\sum_{t\in Z}d_{G[A]}(t)
=2e(G[Z])+e_G(Q,Z)
\le(2k-3)|Z|+(k-1)q+(k-2)|Z|
=(3k-5)|Z|+(k-1)q.
\]
Finally, \(q\le\alpha D\) and \(|Z|=D-q\), so
\(q\le\frac{\alpha}{1-\alpha}|Z|\). Combining the estimates gives
\[
|E(R)|\le\frac{|Z|}{2}
\left(2(k-2)(r-1)+(r-2)\left(3k-5+
(k-1)\frac{\alpha}{1-\alpha}\right)\right)
=\frac{M}{2}|Z|.
\]
This proves \eqref{eq:R-upper}.
\end{proof}

\begin{lemma}\label{lem:R-lower}
For \(y\in Z\), put
\[
c_y=|N(y)\cap A|,\qquad \sigma_y=|R_y\cap A|,
\qquad u_y=|N(y)\cap U|.
\]
Then \(c_y\le r-1\), \(u_y\le k-2\), and
\begin{equation}\label{eq:R-degree}
 d_R(y)>\frac{D s_y}{d(y)}-(\sigma_y+c_y+2)-\min\{q,(r-2)s_y\}.
\end{equation}
\end{lemma}

\begin{proof}
The first two bounds follow from \(y\notin U\cup W\).
Apply \eqref{eq:LW} to \(xy\) with \(S=R_y\). We obtain
\[
 |N(R_y)\cap(A\setminus N(y))|
 >\frac{Ds_y}{d(y)}-(\sigma_y+c_y+1).
\]
Since \(R_y\ne\varnothing\), the set on the left contains \(y\)
itself. Removing \(y\) leaves a subset of \(C_y\). At most \(q\)
members of \(C_y\) lie outside \(Z\). Moreover, each \(t\in R_y\)
has at most \(r-1\) neighbors in \(A\), one of which is \(y\).
Thus \(|C_y|\le(r-2)s_y\). Subtracting \(1\) for \(y\) and at most
\(\min\{q,(r-2)s_y\}\) for the vertices outside \(Z\) gives
\eqref{eq:R-degree}.
\end{proof}

\section{The quadratic bound}\label{sec:quadratic}

We first prove a degree estimate from~\cite{Topo} in our notation.

\begin{lemma}\label{lem:degree-jump}
For every \(y\in Z\), \(R_y\ne\varnothing\) and
\[
d(y)>\frac{D}{2\eta+2}.
\]
\end{lemma}

\begin{proof}
Since \(y\in Z\), it has at most \(k-2\) neighbors in \(U\). Thus
\(|R_y|=d(y)-1-|N(y)\cap U|\ge1\). Choose \(z\in R_y\).
Because \(z\notin U\), \(d_A(z)<\eta\). Also, since \(y\notin U\),
\(c_y=|N(y)\cap A|<\eta\). Apply Lemma~\ref{lem:LW} to the edge
\(xy\) with \(S=\{z\}\). Writing
\(\sigma=|S\cap A|\le1\), we get
\[
\eta>|N(z)\cap(A\setminus N(y))|
>\frac{D}{d(y)}-(\sigma+c_y+1).
\]
Hence \(D/d(y)<\eta+\sigma+c_y+1<2\eta+2\), and the degree bound
follows.
\end{proof}

The next theorem separates the case in which \(D\) is already small
from the case in which Lemma~\ref{lem:degree-jump} forces every vertex
of \(Z\) to have large degree.

\begin{theorem}\label{thm:explicit}
Let \(K>1\). If \(\alpha<1-1/K\), then
\begin{equation}\label{eq:explicit}
D\le \max\left\{K(k-1)(2\eta+2),
\frac{M+2r}{1-\frac1K-\alpha}\right\}.
\end{equation}
\end{theorem}

\begin{proof}
If \(D<K(k-1)(2\eta+2)\), the first bound is immediate. Otherwise,
Lemma~\ref{lem:degree-jump} shows that every \(y\in Z\) has
\(d(y)>K(k-1)\). Since \(1+u_y\le k-1\),
\[
\frac{s_y}{d(y)}=1-\frac{1+u_y}{d(y)}>1-\frac1K.
\]
Since \(\sigma_y\le c_y\le r-1\) and \(q\le\alpha D\),
Lemma~\ref{lem:R-lower} gives
\[
 d_R(y)>\left(1-\frac1K-\alpha\right)D-2r.
\]
Summing over \(Z\) and using Lemma~\ref{lem:R-upper}, we obtain
\[
 |Z|\left(\left(1-\frac1K-\alpha\right)D-2r\right)
 <2|E(R)|\le M|Z|.
\]
The second bound follows since \(|Z|>0\) and \(1-1/K-\alpha>0\).
\end{proof}

\begin{corollary}[Explicit quadratic coefficient]\label{cor:poly}
For every \(k\ge3\), we have \(\Delta(G)\le161k^2\).
The optimal asymptotic leading coefficient in \eqref{eq:explicit},
with \(\eta=Ck\) and \(C,K\) fixed, is approximately \(160.968\).
\end{corollary}

\begin{proof}
First take \(\eta=23k/2\), \(r=\lceil\eta\rceil\), and \(K=7\).
Then
\[
\alpha=\frac{8k-12}{23k}+\frac{2k-4}{21k+2}
<\frac8{23}+\frac2{21}=\frac{214}{483}<\frac67.
\]
Also \(\alpha/(1-\alpha)<214/269\) and
\[
r-1\le\frac{23k-1}{2},\qquad
r-2\le\frac{23k-3}{2},\qquad 2r\le23k+1.
\]
Substitution in the expression for \(M\) gives
\[
\begin{aligned}
 M+2r&\le\frac{35857k^2-51832k+6291}{538}
 \le\frac{200}{3}k^2\\
 &=161k^2\left(\frac67-\frac{214}{483}\right)
 \le161k^2\left(\frac67-\alpha\right).
\end{aligned}
\]
The second inequality holds because
\((29k^2+155496k-18873)/1614>0\) for \(k\ge3\).
The other term in \eqref{eq:explicit} satisfies
\[
K(k-1)(2\eta+2)=7(k-1)(23k+2)<161k^2.
\]
It follows that \(d(x)\le161k^2\). Since \(x\) was arbitrary, this
proves Theorem~\ref{thm:main}.

For the asymptotic optimization, set \(\eta=Ck\), where \(C>3+\sqrt5\),
and define
\[
a(C)=\frac4C+\frac1{C-1},\qquad
F(C)=5+\frac{a(C)}{1-a(C)}.
\]
For fixed \(K>1\) with \(a(C)<1-1/K\), we have
\(\alpha=a(C)+O_C(k^{-1})\) and \(M=CF(C)k^2+O_C(k)\). Hence
\[
D\le\left(\mathcal M(C,K)+O_{C,K}(k^{-1})\right)k^2,
\quad
\mathcal M(C,K)=\max\left\{2KC,
\frac{CF(C)}{1-1/K-a(C)}\right\}.
\]
For fixed \(C\), the first term increases with \(K\) and the second
decreases. They are equal at
\[
K=\frac{F(C)+2}{2(1-a(C))},
\]
which reduces the coefficient to
\[
\mathcal M(C)=\frac{C(7-6a(C))}{(1-a(C))^2}.
\]

To locate the minimum, write \(u=C-5\). Differentiating gives
\[
 \mathcal M'(C)=\frac{C\bigl(7u^5+49u^4-163u^3-2067u^2-5088u-3082\bigr)}
 {(C^2-6C+4)^3}.
\]
The polynomial in parentheses has exactly one positive root by
Descartes' rule of signs. It changes sign between \(u=6.49307\)
and \(u=6.49308\). Thus the minimum occurs at \(C\approx11.49307\),
with \(K\approx7.0028\) and \(\mathcal M(C)\approx160.96768\).
In particular, the fixed choices \(C=11.4931\) and \(K=7.0028\)
give \(\mathcal M(C,K)<160.968\).
\end{proof}

\section{A sharper result for \texorpdfstring{\(C_6\)}{C6}-free graphs}\label{sec:c6}

The exclusion of \(C_6\) severely restricts the edges between the
neighborhoods of adjacent vertices. We use this restriction to estimate
curvature directly.

For an edge \(xy\), write \(D=d(x)\ge d=d(y)\),
\(C=N(x)\cap N(y)\), \(c=|C|\), and
\[
X=N(x)\setminus(N(y)\cup\{y\}),\qquad
Y=N(y)\setminus(N(x)\cup\{x\}).
\]

We call the edges between \(X\) and \(Y\cup C\) \emph{cross-edges}.

\begin{lemma}\label{lem:star-test}
Suppose \(G\) is \(C_6\)-free and \(D\ge d\ge3\).
If there are any cross-edges, they all share an endpoint.
When \(\kappa(x,y)>0\), the following bounds hold.
\begin{equation}\label{eq:star}
\begin{array}{cc}
\text{cross-edge structure}&\text{bound on }D\\ \hline\noalign{\vskip 3pt}
\text{empty}&\displaystyle D<\frac{d(2c+2)}{d-1}\\[1ex]
\text{star centered in }X&\displaystyle D<\frac{d(2c+3)}{d-1}\\[1ex]
\text{star centered in }Y&\displaystyle D<\frac{d(2c+2)}{d-2}\\[1ex]
\text{star centered in }C&\displaystyle D<\frac{d(2c+1)}{d-2}.
\end{array}
\end{equation}
\end{lemma}

\begin{proof}
Two disjoint cross-edges \(u_1v_1,u_2v_2\), with \(u_i\in X\) and
\(v_i\in Y\cup C\), would give the cycle
\[
x-u_1-v_1-y-v_2-u_2-x.
\]
Thus the bipartite graph has matching number at most one. Its edges are
pairwise intersecting, and in a bipartite graph they must all have a
common endpoint.

Set \(f(x)=0,\ f(y)=1\), put \(f=-1\) on \(X\), and put \(f=1\) on
\(Y\cup C\). If cross-edges are present, change the value at their common
endpoint to \(0\). Every adjacent pair in \(\N[x]\cup\N[y]\) receives values
differing by at most one. Since all values lie in \([-1,1]\), the assignment
is 1-Lipschitz for the graph metric on this set and therefore extends to a
1-Lipschitz function on \(G\). Substitution into
\eqref{eq:dual-test} gives the upper bounds
\[
\begin{array}{cc}
\text{cross-edge structure}&\text{upper bound for }\kappa(x,y)\\ \hline\noalign{\vskip 3pt}
\text{no cross-edges}
 &\dfrac{2c+2}{D}-\dfrac{d-1}{d}\\[1.1ex]
\text{center in }X
 &\dfrac{2c+3}{D}-\dfrac{d-1}{d}\\[1.1ex]
\text{center in }Y
 &\dfrac{2c+2}{D}-\dfrac{d-2}{d}\\[1.1ex]
\text{center in }C
 &\dfrac{2c+1}{D}-\dfrac{d-2}{d}.
\end{array}
\]
In each case the applicable upper bound must be positive, which
gives \eqref{eq:star}.
\end{proof}

\begin{lemma}\label{lem:p5}
If a graph \(H\) has minimum degree at least \(2\) and contains no
\(P_5\), then every connected component of \(H\) has at most four
vertices.
\end{lemma}

\begin{proof}
Let \(P\) be a longest path in a component of \(H\). It has three or
four vertices. If the component contains a vertex outside \(P\), then
some such vertex \(w\) has a neighbor on \(P\). Neither endpoint of
\(P\) can be adjacent to \(w\). If \(P\) has four vertices, \(w\) cannot
meet both internal vertices either, since inserting \(w\) between them
would give a \(P_5\). Thus \(w\) has exactly one neighbor on \(P\) and
a second neighbor \(u\) outside \(P\). Following \(uw\) to the internal
vertex and then continuing to the farther endpoint of \(P\) gives a
longer path in either case.
\end{proof}

\begin{lemma}\label{lem:c6-prelim}
Let \(G\) satisfy the hypotheses of Theorem~\ref{thm:c6}, and suppose
that \(x\) is a vertex of maximum degree \(D\ge9\). Then every component
of \(G[N(x)]\) has order four and minimum degree at least two.
\end{lemma}

\begin{proof}
Put \(A=N(x)\), \(J=G[A]\), and \(c_y=d_A(y)\) for \(y\in A\).
We use \(X,Y,C\) as defined above for the edge \(xy\).
We first prove that \(\delta(J)\ge2\). If \(c_y=0\), every applicable
row of \eqref{eq:star} gives \(D<6\), a contradiction.

Now suppose \(c_y=1\). Since \(D\ge9\), the only possibility in
\eqref{eq:star} is \(d(y)=3\) with all cross-edges incident to the
unique vertex \(b\in Y\). Write \(C=\{a\}\). There must be a
cross-edge \(ub\) with \(u\in X\). By the preceding paragraph,
\(u\) has a neighbor \(v\) in \(J\). We have \(v\ne y\) because
\(u\in X\), and \(v\ne a\) because no cross-edge meets \(a\).
Thus
\[
 x-v-u-b-y-a-x
\]
is a \(C_6\), a contradiction. Hence \(c_y\ge2\) for all \(y\in A\).

A \(P_5\) in \(J\) would close through \(x\) to form a \(C_6\).
Lemma~\ref{lem:p5} therefore shows that every component of \(J\)
has order three or four. If a component has order three, it is a
triangle, say \(yab\). For the edge \(xy\), no edge joins \(X\) to
\(C=\{a,b\}\), since the triangle is a component of \(J\).
An edge \(uw\) with \(u\in X\) and \(w\in Y\) would give the cycle
\(x-u-w-y-a-b-x\). There are consequently no cross-edges, and
\eqref{eq:star} gives
\[
 D<\frac{6d(y)}{d(y)-1}\le9,
\]
again a contradiction.
\end{proof}

\begin{proof}[Proof of Theorem~\ref{thm:c6}]
By Theorem~\ref{thm:main} with \(k=3\), the degrees of \(G\) are
bounded. We may therefore choose a vertex \(x\) of maximum degree
\(D\). Suppose \(D\ge9\). By Lemma~\ref{lem:c6-prelim}, every
component of \(J=G[N(x)]\) has order four and minimum degree at
least two. In particular, \(4\mid D\), so \(D\ge12\).

Choose a component \(F\) of \(J\). If \(F\) has a vertex \(y\) of
degree two in \(F\), write \(a,b\) for its two neighbors in \(F\)
and \(u\) for the fourth vertex. Since \(u\) has degree at least
two in \(F\) and is not adjacent to \(y\), it is adjacent to both
\(a\) and \(b\). For \(xy\), the two cross-edges \(ua,ub\) force
the star to be centered at \(u\in X\). Thus
\[
 D<\frac{7d(y)}{d(y)-1}\le\frac{21}{2}<12.
\]

Otherwise \(F\) is a \(K_4\). Choose \(y\in F\) and two distinct
vertices \(a,b\) of \(F\) other than \(y\). For \(xy\), there are
no edges from \(X\) to \(C=V(F)\setminus\{y\}\). An edge \(uw\)
from \(X\) to \(Y\) would give the cycle \(x-u-w-y-a-b-x\).
Since \(d(y)\ge4\), the first row of \eqref{eq:star} gives
\[
 D<\frac{8d(y)}{d(y)-1}\le\frac{32}{3}<12.
\]
Both cases contradict \(D\ge12\), proving the bound.

For sharpness, let \(G=K_1\vee(C_4\cup C_4)\) and let \(x\) be the
vertex of degree eight. Every cycle lies in the join of \(x\) with
one of the two squares, so \(G\) is \(C_6\)-free. Its minimum degree
is three. Label one square \(v,a,z,b,v\), and let \(B\) be the vertex
set of the other square.

For the spoke \(xv\), normalize \(f(x)=0\), \(f(v)=1\) in
\eqref{eq:dual-test}. Put \(s=f(a)+f(b)\). Then \(s\le2\),
\(f(z)\ge s/2-1\), and \(f(w)\ge-1\) for \(w\in B\). Hence
\[
\begin{aligned}
 \Delta f(x)-\Delta f(v)
 &=1+\frac{1+s+f(z)+\sum_{w\in B}f(w)}8-\frac{s}{3}\\
 &\ge\frac12-\frac{7s}{48}\ge\frac5{24}.
\end{aligned}
\]
Equality holds when \(f(a)=f(b)=1\), \(f(z)=0\), and \(f=-1\)
on \(B\). For the cycle edge \(va\), normalize \(f(v)=0\) and
\(f(a)=1\). Since \(bz\) is an edge,
\[
 \Delta f(v)-\Delta f(a)=\frac{4+f(b)-f(z)}3\ge1,
\]
with equality for \(f=d(v,\cdot)\). By symmetry these two
calculations cover every edge, proving sharpness.
\end{proof}

\section{A \texorpdfstring{\(Q_3\)}{Q3}-free family and an open problem}\label{sec:questions}

For every fixed finite graph \(H\), the results of
Song~\cite{SongDraft} and Lu~\cite{Topo} give a bound on the maximum
degree of a positively curved graph of sufficiently large minimum
degree when \(H\) is excluded as a minor or as a topological minor.
Indeed, one may apply the corresponding result for \(K_t\) with
\(t=\max\{5,|V(H)|\}\). We ask when excluding \(H\) as a subgraph
suffices.

\begin{question}\label{q:subgraph-meta}
For which finite graphs \(H\) do there exist constants
\(\delta_H,\Delta_H\) such that every positively curved \(H\)-free graph
\(G\) with \(\delta(G)\ge\delta_H\) satisfies
\(\Delta(G)\le\Delta_H\)?
\end{question}

Theorem~\ref{thm:main} and the result of Lin and You~\cite{LinYou}
give an affirmative answer for all even cycles. The answer is also
affirmative for \(K_t^{(2)}\) by~\cite{Topo} for \(t\ge5\), and hence
for smaller \(t\) by containment.

Let \({\cal G}\) be any family of positively curved graphs with
unbounded minimum degree. If the answer to
Question~\ref{q:subgraph-meta} is affirmative for \(H\), then every
\(G\in{\cal G}\) with \(\delta(G)>\max\{\delta_H,\Delta_H\}\) must
contain \(H\). In particular, the \(d\)-dimensional hypercube \(Q_d\)
is \(d\)-regular and has curvature \(2/d\) on each edge~\cite{LLY}.
Thus \(H\) must be a subgraph of some hypercube.

We originally conjectured that this necessary condition was sufficient.
The following family, identified with the help of ChatGPT, disproves
the conjecture already for \(H=Q_3\).

\begin{theorem}\label{thm:q3-free-family}
For every odd prime power \(q\equiv2\pmod 3\), there exists a connected
\(q\)-regular bipartite graph \(G_q\) on \(q^2-1\) vertices that is
\(Q_3\)-free and has Lin--Lu--Yau curvature \(2/q\) on every edge.
\end{theorem}

\begin{proof}
Let \(V=\mathbb F_q^2\), and let \(V^*\) be its dual space. For a nonzero
vector \(x\in V\), write \([x]=\{x,-x\}\), and use the same notation for
a nonzero linear form \(\ell\in V^*\). Define a bipartite graph \(G_q\)
with parts
\[
\mathcal P=\{[x]:x\in V\setminus\{0\}\},\qquad
\mathcal L=\{[\ell]:\ell\in V^*\setminus\{0\}\},
\]
where \([x]\) and \([\ell]\) are adjacent if
\(\ell(x)\in\{1,-1\}\). The condition is independent of the chosen
representatives. The resulting graph is the incidence graph of the homology
semibiplane obtained from \(\mathrm{PG}(2,q)\) by the involution
\(x\mapsto -x\) in affine coordinates~\cite{Moorhouse}.

Each part has \((q^2-1)/2\) vertices. For a fixed point \([x]\),
each neighboring form class has a unique representative with
\(\ell(x)=1\). There are \(q\) such forms. Interchanging vectors
and forms gives the same count for a form vertex. Thus \(G_q\)
is \(q\)-regular and has \(q^2-1\) vertices.

To see that \(G_q\) is connected, first consider two point vertices
\([x]\) and \([y]\). If \(x,y\) are linearly independent, there is a
form \(\ell\) with \(\ell(x)=\ell(y)=1\), giving a path of length two.
If \(x,y\) are proportional but \([x]\ne[y]\), choose \(z\) independent
of them. There are forms \(\ell_1,\ell_2\) with
\(\ell_1(x)=\ell_1(z)=1\) and \(\ell_2(z)=\ell_2(y)=1\), giving a path
\([x],[\ell_1],[z],[\ell_2],[y]\). Every form vertex has a neighbor, so
all vertices lie in this component.

We compute the curvature using the dual formula
\eqref{eq:dual-test}. By a linear change of coordinates, any edge can be
written as \(x_0=[(1,0)]\) and \(y_0=[\ell_0]\), where
\(\ell_0(s,t)=s\). Put
\[
\ell_b(s,t)=s+bt,\qquad p_c=(1,c)\qquad (b,c\in\mathbb F_q).
\]
Then
\[
N(x_0)=\{[\ell_b]:b\in\mathbb F_q\},\qquad
N(y_0)=\{[p_c]:c\in\mathbb F_q\}.
\]
For every
\(b\ne0\), the vertices \([\ell_b]\) and \([p_{-2/b}]\) are adjacent,
since \(\ell_b(p_{-2/b})=-1\). These pairs match
\(N(x_0)\setminus\{y_0\}\) bijectively with
\(N(y_0)\setminus\{x_0\}\).

Let \(f\) be any function admissible in \eqref{eq:dual-test}, so that
\(f(y_0)-f(x_0)=1\). The matching gives
\[
q\bigl(\Delta f(x_0)-\Delta f(y_0)\bigr)
=q+1+\sum_{b\in\mathbb F_q^\times}
  \bigl(f([\ell_b])-f([p_{-2/b}])\bigr)
\ge q+1-(q-1)=2,
\]
because each matched pair is an edge. The distance function
\(f(v)=d(x_0,v)\) attains equality, since for \(b\ne0\) we have \(f([\ell_b])=1\) and
\(f([p_{-2/b}])=2\). Hence \(\kappa(x_0,y_0)=2/q\). The same calculation
applies to every edge.

It remains to prove that \(G_q\) is \(Q_3\)-free. Suppose that a copy of
\(Q_3\) is present. Its two color classes give four distinct point
vertices \([x_1],\ldots,[x_4]\) and four distinct form vertices
\([\ell_1],\ldots,[\ell_4]\), indexed so that
\[
\ell_i(x_j)\in\{1,-1\}\qquad\text{whenever }i\ne j.
\]
Changing signs of representatives, we may assume
\(\ell_1(x_j)=1\) for \(j=2,3,4\), and
\(\ell_i(x_1)=1\) for \(i=2,3,4\). The vectors \(x_1,x_2\) are
linearly independent. Indeed, if \(x_2=\lambda x_1\), their common
neighbor \([\ell_3]\) would force \(\lambda=\pm1\), contrary to
\([x_1]\ne[x_2]\). In the basis \(x_1=(1,0)\), \(x_2=(0,1)\),
we have, for some \(a,b\in\mathbb F_q\),
\[
\ell_1=(a,1),\qquad \ell_2=(1,b).
\]
Since \([\ell_3]\) and \([\ell_4]\) are distinct common neighbors
of \([x_1]\) and \([x_2]\), we may interchange the indices \(3,4\)
simultaneously on the points and forms so that
\(\ell_3=(1,1)\) and \(\ell_4=(1,-1)\). Also \(a\notin\{1,-1\}\),
since otherwise \([\ell_1]\) would equal \([\ell_3]\) or \([\ell_4]\).

Write \(x_3=(u,1-au)\) and \(x_4=(v,1-av)\), using
\(\ell_1(x_3)=\ell_1(x_4)=1\). The incidences of \(x_3\) with
\(\ell_4\), and of \(x_4\) with \(\ell_3\), together with
\([x_3],[x_4]\ne[x_2]\), force
\[
x_3=\left(\frac{2}{1+a},\frac{1-a}{1+a}\right),\qquad
x_4=\left(\frac{-2}{1-a},\frac{1+a}{1-a}\right).
\]
Now write \(\ell_2(x_3)=\varepsilon\) and
\(\ell_2(x_4)=\eta\), where \(\varepsilon,\eta\in\{1,-1\}\). The two
incidences give
\[
2+b(1-a)=\varepsilon(1+a),\qquad
-2+b(1+a)=\eta(1-a).
\]
If \(\varepsilon=1\), the first equation gives \(b=-1\), so
\([\ell_2]=[\ell_4]\), a contradiction. If \(\eta=-1\), the second gives
\(b=1\), so \([\ell_2]=[\ell_3]\), also a contradiction. Thus
\(\varepsilon=-1\) and \(\eta=1\). The equations then imply
\[
b=\frac{a+3}{a-1}=\frac{3-a}{1+a},\qquad a^2=-3.
\]
Consequently \(\omega=(a-1)/2\) satisfies
\(\omega^2+\omega+1=0\). Since the characteristic is not three,
\(\omega\ne1\), so \(\omega\) has order three in \(\mathbb F_q^\times\).
This contradicts \(3\nmid(q-1)\). Thus \(G_q\) is \(Q_3\)-free.
\end{proof}

Taking \(q=5^{2m+1}\) for \(m=0,1,2,\ldots\) gives
\(\delta(G_q)=\Delta(G_q)=q\to\infty\). Hence the answer to
Question~\ref{q:subgraph-meta} is negative for every graph \(H\)
containing \(Q_3\). It remains to determine which \(Q_3\)-free
subgraphs of hypercubes admit such a degree bound.

\end{document}